\documentclass[11pt]{article}

\RequirePackage[a4paper,top=2.5cm,bottom=2.5cm,left=2.0cm,right=2.0cm,marginparwidth=1.75cm]{geometry}
\RequirePackage[OT1]{fontenc}
\RequirePackage{chngpage}
\RequirePackage{tabularx}
\RequirePackage{multirow}

\RequirePackage{amsmath}
\RequirePackage{amsthm}
\RequirePackage{amssymb}
\RequirePackage{amsfonts}
\RequirePackage{bm}
\RequirePackage{mathrsfs}
\RequirePackage{extarrows}
\RequirePackage{appendix}

\RequirePackage{float}
\RequirePackage{algpseudocode,algorithm}
\RequirePackage{booktabs}
\RequirePackage{threeparttable}
\RequirePackage{graphicx}

\RequirePackage[colorlinks=true,citecolor=blue,urlcolor=blue,linkcolor=blue]{hyperref}
\RequirePackage{makeidx}
\RequirePackage[authoryear,round]{natbib}
\RequirePackage{xr}

\newtheorem{assumption}{Assumption}[section]
\newtheorem{theorem}{Theorem}[section]
\newtheorem{lemma}{Lemma}[section]

\newtheorem{remark}{Remark}[section]

\allowdisplaybreaks[4]

\title{Central Limit Theorem for Linear Spectral Statistics of High-Dimensional Separable Covariance Matrices under General Conditions}

\author{
Jinyi Ren\thanks{Email: \texttt{jyren2018@mail.ustc.edu.cn}},
Xiao Han\thanks{Email: \texttt{xhan011@ustc.edu.cn}},
Qing Yang\thanks{Email: \texttt{yangq@ustc.edu.cn}},
and Yu Chen\thanks{Email: \texttt{cyu@ustc.edu.cn}}\\[0.5em]
{\small School of Management, University of Science and Technology of China}
}
\date{\today}

\begin{document}

\maketitle

\begin{abstract}

We establish a joint central limit theorem for linear spectral statistics of high-dimensional separable sample covariance matrices
\[
\mathbf S_n=n^{-1}\mathbf{T}_{1n}\mathbf{X}_n\mathbf{T}_{2n}\mathbf{X}_n^*\mathbf{T}_{1n}^*.
\]
Our result allows for general finite fourth moments of the entries of $\mathbf X_n$ without imposing Gaussian moment-matching conditions. In addition, neither $\mathbf T_{1n}^*\mathbf T_{1n}$ nor $\mathbf T_{2n}$ is required to be diagonal, and $\mathbf T_{2n}$ may be indefinite. The proof relies on a novel linearization  technique for the analysis of the Stieltjes transform. Two Monte Carlo experiments illustrate the accuracy of our theoretical results.

\vspace{0.5cm}
\end{abstract}

\section{Introduction}

Separable sample covariance matrices provide a natural framework for modeling high-dimensional data with dependence across both variables and observations. Such models arise in various settings, including high-dimensional time series analysis \citep{paul2009no} and neural network Jacobians \citep{li2026spectral}. Their spectral analysis in the proportional regime, where the dimension is comparable to the sample size, is an important topic in random matrix theory.

In this paper, we consider the separable sample covariance matrix  defined by
\begin{align*}
    \mathbf{S}_n=\frac{1}{n}\mathbf{T}_{1n}\mathbf{X}_n\mathbf{T}_{2n}\mathbf{X}_n^*\mathbf{T}_{1n}^*,
\end{align*}
where $\mathbf{X}_n=(x_{jk})_{p\times n}$ is a $p\times n$ random matrix consisting of independent, centered, and standardized entries, $\mathbf{T}_{1n}$ is a $p\times p$ matrix, and $\mathbf{T}_{2n}$ is a $n\times n$ Hermitian matrix. The empirical spectral distribution (ESD) of $\mathbf{S}_n$ is defined as
\begin{align*}
    F^{\mathbf{S}_n}(x)\triangleq\frac{1}{p}\sum_{j=1}^pI_{\left\{\lambda_j\leq x\right\}}=\frac{1}{p}\sum_{j=1}^pI_{\left[\lambda_j,+\infty\right)}(x),
\end{align*}
where $\lambda_1,\dots,\lambda_p$ are the eigenvalues of $\mathbf{S}_n$. A linear spectral statistic (LSS) of $\mathbf{S}_n$ is a quantity of the form
\begin{align*}
    \frac{1}{p}\sum_{j=1}^pf\left(\lambda_j\right)=\int f(x)\mathrm{d}F^{\mathbf{S}_n}(x),
\end{align*}
where $f$ is some continuous and bounded real-valued function on $(-\infty,+\infty)$.

Setting $\mathbf{T}_{2n}=\mathbf{I}_n$ reduces $\mathbf{S}_n$ to a  traditional sample covariance matrix with population covariance matrix $\mathbf{T}_{1n}\mathbf{T}_{1n}^*$:
$$
\mathbf{B}_n=\frac{1}{n}\mathbf{T}_{1n}\mathbf{X}_n\mathbf{X}_n^*\mathbf{T}_{1n}^*
=\frac{1}{n}\sum_{k=1}^n\mathbf{T}_{1n}\mathbf{x}_k\mathbf{x}_k^*\mathbf{T}_{1n}^*,
$$
where $\mathbf{X}_n=(\mathbf{x}_1,\ldots,\mathbf{x}_n)$. The Mar\v{c}enko--Pastur law and its extensions characterize thed limiting spectral distributions (LSDs) \citep{Marcenko1967distribution,silverstein1995on,silverstein1995strong,bai1999methodologies}. \citet{silverstein1995analysis} further studied the analytic properties and support of the LSD. Under suitable conditions, \citet{bai1998no} proved no eigenvalue outside the support of the LSD, while \citet{bai1999exact} proved the exact separation of sample and population eigenvalues. For the fluctuation of the eigenvalues, \citet{bai2004CLT} established a central limit theorem (CLT) for LSS under a Gaussian fourth-moment matching condition and an analyticity assumption on the test functions. Subsequently, \citet{pan2008central} and \citet{zheng2015substitution} relaxed the fourth-moment matching condition. More recently, \citet{najim2016gaussian} established Gaussian fluctuations for LSS under a finite fourth-moment assumption and relaxed the analyticity requirement to  $C^3$ test functions.

For separable sample covariance matrices, \citet{zhang2006spectral} established the LSD, and \citet{paul2009no} proved no eigenvalue outside the support of the LSD.  CLTs for LSS were subsequently established by \citet{bai2019central},  \citet{li2021central} and \citet{li2027high-dimensional} under different moment and structural assumptions.
Specifically, \citet{bai2019central} imposes a Gaussian-type fourth-moment matching condition on the entries of $\mathbf{X}_n$, namely,
$
\mathbb{E}|x_{jk}|^4-|\mathbb{E}(x_{jk}^2)|^2-2\left(\mathbb{E}|x_{jk}|^2\right)^2=0
$.
Although \citet{li2021central} and \citet{li2027high-dimensional} allow for non-Gaussian fourth moments, they require either $\mathbf{T}_{1n}^*\mathbf{T}_{1n}$ or $\mathbf{T}_{2n}$ to be diagonal.   Consequently, the existing results do not cover the general setting in which the entries of $\mathbf{X}_n$ have non-Gaussian fourth moments and neither $\mathbf{T}_{1n}^*\mathbf{T}_{1n}$ nor $\mathbf{T}_{2n}$ is diagonal. To address this gap, in this paper we develop a novel linearization approach and establish a CLT for LSS that accommodates general finite fourth moments without imposing a diagonality restriction on either $\mathbf{T}_{1n}^*\mathbf{T}_{1n}$ or $\mathbf{T}_{2n}$.

The rest of the paper is organized as follows. Section \ref{sec main: main result} introduces the preliminaries, states the main result (Theorem \ref{thm main: CLT for B_n}), and reduces its proof to that of Lemma \ref{lemma main: CLT for M_n(z)}. Section \ref{sec simulation} presents the simulation studies. The proof of Lemma \ref{lemma main: CLT for M_n(z)} is given in the supplementary material.

\subsection{Notation}\label{sec intro: notation}

We introduce some notation that will be used throughout the paper.  For a complex number $z$, $\Re(z)$ and $\Im(z)$ denote its real and imaginary parts, respectively. We define $\mathbb C^+\triangleq\{z\in\mathbb C:\Im(z)>0\}$, $\mathbb C^-\triangleq\{z\in\mathbb C:\Im(z)<0\}$, and $\mathbb R^+\triangleq\{z\in\mathbb R:z>0\}$. The notation $\operatorname{supp}(\cdot)$ denotes the support of a measure or function.  For $a,b\in\mathbb R$, we write $a\wedge b\triangleq\min\{a,b\}$ and $a\vee b\triangleq\max\{a,b\}$.
Let $\mathbf 1_n$ and $\mathbf 0_n$ denote the $n$-dimensional vectors of ones and zeros, respectively, and let $\mathbf e_k$ denote the unit vector with  the $k$-th entry being 1 and all  other entries being 0. We write $\mathbf I_n$ for the $n\times n$ identity matrix and $\mathbf 0_{p\times n}$ for the $p\times n$ zero matrix.  Let $\mathbf E_{kj}$ denote the square matrix whose $(k,j)$-th entry is 1 and all other entries are zero. The dimensions of $\mathbf e_k$ and $\mathbf E_{kj}$ may be omitted when there is no ambiguity. Zero blocks in block matrices may also be left blank. For example, we write
$$
\begin{pmatrix}
\mathbf I_p & \mathbf 0_{p\times n}\\
\mathbf 0_{n\times p} & \mathbf 0_{n\times n}
\end{pmatrix}
=
\begin{pmatrix}
\mathbf I_p &\\
&\mathbf 0_{n\times n}
\end{pmatrix}.
$$
For a matrix $\mathbf A$, $\mathbf A^*$ and $\mathbf A'$ denote its conjugate transpose and transpose, respectively, and $\|\mathbf A\|$ denotes its spectral norm. We write $\operatorname{diag}(\mathbf A)$ for the diagonal matrix formed from the diagonal entries of $\mathbf A$. For Hermitian $\mathbf A$, $\lambda_{\max}{(\mathbf A)}$ and $\lambda_{\min}{(\mathbf A)}$ denote its largest and smallest eigenvalues, respectively. We also define $\operatorname{tr}^m(\mathbf A)\triangleq[\operatorname{tr}(\mathbf A)]^m$ and $\operatorname{tr}^*(\mathbf A)\triangleq\overline{\operatorname{tr}(\mathbf A)}$. For a matrix partitioned into four blocks, we write $\mathbf A=\begin{pmatrix}(\mathbf A)_1&(\mathbf A)_2\\(\mathbf A)_3&(\mathbf A)_4\end{pmatrix}$.
Recall that $\mathbf X_n=(\mathbf x_1,\ldots,\mathbf x_n)$. For $\mathcal I\subset\{1,\ldots,n\}$, let $\mathbb E_{\mathcal I}$ denote conditional expectation with respect to $\sigma(\{\mathbf x_k:k\in\mathcal I\})$. In particular, $\mathbb E_0=\mathbb E_\varnothing=\mathbb E$, $\mathbb E_k=\mathbb E_{\{1,\ldots,k\}}$, $\mathbb E_{\{-k\}}=\mathbb E_{\{1,\ldots,n\}\setminus\{k\}}$, and $\mathbb E_{\{-k,-j\}}=\mathbb E_{\{1,\ldots,n\}\setminus\{k,j\}}$.
Finally, for deterministic sequences, $a_n=o(b_n)$ means $a_n/b_n\to0$, while $a_n=O(b_n)$ means that $|a_n/b_n|$ is uniformly bounded. For random sequences, $a_n=o_p(b_n)$ means $a_n/b_n\to0$ in probability, and $a_n=o_{L^m}(b_n)$ means $a_n/b_n\to0$ in $L^m$. We write $a_n=O_{L^m}(b_n)$ if $\sup_n\mathbb E|a_n/b_n|^m<\infty$.

\section{Main Result}\label{sec main: main result}

In this section, we establish the CLT for LSS of high-dimensional separable sample covariance matrices
under general conditions. We then reduce the proof of this result to that of a CLT for a stochastic process associated with the Stieltjes transform.

\subsection{Preliminaries}
We first introduce the assumptions used throughout the paper.
\begin{assumption}\label{assumption main: CLT}
    \begin{itemize}
        \item[(1)] $\mathbf{X}_n=(x_{jk})_{p\times n}$ is a $p\times n$ random matrix consisting of independent and identically distributed (i.i.d.) complex random variables with $\mathbb{E}(x_{jk})=0$, $\mathbb{E}|x_{jk}|^2=1$, $\mathbb{E}|x_{jk}|^4=\mathbb{E}|x_{11}|^4<+\infty$, $j=1,\dots,p$, $k=1,\dots,n$.

        \item[(2)] $\mathbf{T}_{1n}$ is a $p\times p$ deterministic matrix and $\mathbf{T}_{2n}$ is an $n\times n$ deterministic Hermitian matrix.

        \item[(3)] As $n\to+\infty$, the empirical spectral distributions of $\mathbf{T}_{1n}^*\mathbf{T}_{1n}$ and $\mathbf{T}_{2n}$, denoted by $H_{1n}=F^{\mathbf{T}_{1n}^*\mathbf{T}_{1n}}=F^{\mathbf{T}_{1n}\mathbf{T}_{1n}^*}$ and $H_{2n}=F^{\mathbf{T}_{2n}}$ respectively, converge weakly to two cumulative distribution functions $H_1\neq I_{[0,+\infty)}$ and $H_2\neq I_{[0,+\infty)}$, respectively. Without loss of generality, we assume that $\liminf_n\lambda_{\max}(\mathbf{T}_{2n})>0$ (replacing $\mathbf{T}_{2n}$ by $-\mathbf{T}_{2n}$ if necessary). In addition, the spectral norms of $\mathbf{T}_{1n}$ and $\mathbf{T}_{2n}$ are both bounded in $n$.
        \item[(4)] $p=p(n)$ with $\frac{p}{n}=c_n\xrightarrow{n\to+\infty}c>0$.
    \end{itemize}
\end{assumption}

\begin{remark}
  In this remark we discuss the assumptions above and compare them with those in \citet{bai2019central} and \citet{li2021central}.

\begin{itemize}
\item[(1)] The i.i.d. assumption on the entries of $\mathbf X_n$ in Assumption \ref{assumption main: CLT}(1) can be relaxed to independence, provided that $\mathbb E(x_{jk})=0$, $\mathbb E|x_{jk}|^2=1$, $\mathbb E(x_{jk}^2)=\mathbb E(x_{11}^2)$, and $\mathbb E|x_{jk}|^4=\mathbb E|x_{11}|^4<\infty$ for $j=1,\ldots,p$ and $k=1,\ldots,n$, and, for each $\delta>0$,
\begin{equation}\label{eq main: E(|x|^4I_[|x|>delta n])}
\frac{1}{\delta^4pn}\sum_{j=1}^p\sum_{k=1}^n\mathbb E\left(|x_{jk}|^4I_{(|x_{jk}|>\delta\sqrt n)}\right)\longrightarrow0.
\end{equation}
These conditions are weaker than the moment assumptions in Theorem 2.1 of \citet{bai2019central} and Theorem 1.2(ii) and (iii) of \citet{li2021central}, as the specified moments need only be identical across entries, without being required to match any particular Gaussian moments.

\item[(2)] No diagonality restriction is imposed on either $\mathbf T_{1n}^*\mathbf T_{1n}$ or $\mathbf T_{2n}$. Moreover, $\mathbf T_{2n}$ is only required to be Hermitian and may be indefinite. In particular, the corresponding diagonal restriction on $\mathbf T_{2n}$ in Theorem 1.2(i) of \citet{li2021central} is not needed.

\item[(3)] The weak convergence of the ESDs of $\mathbf T_{1n}^*\mathbf T_{1n}$ and $\mathbf T_{2n}$, together with the boundedness of their spectral norms and the proportional growth condition $p/n\to c>0$, are standard assumptions in random matrix theory; see, for example, \citet{bai2004CLT}, \citet{pan2008central}, \citet{bai2019central} and \citet{li2021central}.

\item[(4)] The requirement that $\mathbf T_{1n}$ and $\mathbf T_{2n}$ be deterministic can also be relaxed. Specifically, suppose that $\mathbf X_n$ is independent of  both $\mathbf T_{1n}$ and $\mathbf T_{2n}$. If the conditions on $\mathbf T_{1n}$ and $\mathbf T_{2n}$ in Assumption \ref{assumption main: CLT}(3) and the additional convergence conditions in Theorem \ref{thm main: CLT for B_n} hold almost surely with nonrandom limits $H_1$, $H_2$, $h_e$ and $h_{cov}$, then the conclusion of the theorem holds.

\end{itemize}
\end{remark}

Before stating the main theorem, we recall the Stieltjes transform, a standard tool in random matrix theory for characterizing the LSD of separable sample covariance matrices.
The Stieltjes transform of a cumulative distribution function (c.d.f.) $G(x)$ is defined as
\begin{align*}
    m_G(z)=\int\frac{1}{x-z}\mathrm{d}G(x),\quad\Im(z)\neq0.
\end{align*}
Therefore, the Stieltjes transform of the ESD of $\mathbf{S}_n$ is
\begin{align*}
    m_{F^{\mathbf{S}_n}}(z)=\int\frac{1}{x-z}\mathrm{d}F^{\mathbf{S}_n}(x)=\frac{1}{p}\mathrm{tr}\left[(\mathbf{S}_n-z\mathbf{I}_p)^{-1}\right],\quad\Im(z)\neq0.
\end{align*}
 \citet{zhang2006spectral} established the LSD of separable sample covariance matrices under conditions weaker than Assumption \ref{assumption main: CLT}. Thus, the LSD of $\mathbf{S}_n$ exists under Assumption \ref{assumption main: CLT}. For convenience, we present their result in our notation as Lemma \ref{add-lemmaLSD} below.

\begin{lemma}[Theorem 1.2.1 in \citet{zhang2006spectral}]\label{add-lemmaLSD}
    Under Assumption \ref{assumption main: CLT}, with probability 1, as $n\to+\infty$, the empirical spectral distribution of $\mathbf{S}_n$ converges weakly to some non-random probability distribution function $F(x)=F^{c,H_1,H_2}(x)$ for which if $H_1\equiv I_{[0,\infty)}$ or $H_2\equiv I_{[0,\infty)}$, then $F\equiv I_{[0,\infty)}$; otherwise if for each $z\in\mathbb{C}^+$,
    \begin{equation}\label{eq Mn1: LSD of general}
        \left\{\begin{array}{l}
            s(z)=-z^{-1}(1-c^{-1})-z^{-1}c^{-1}\int\frac{1}{1+q_1(z)y}\mathrm{d}H_2(y)\\
            s(z)=-z^{-1}\int\frac{1}{1+q_2(z)x}\mathrm{d}H_1(x)\\
            s(z)=-z^{-1}-c^{-1}q_1(z)q_2(z)
        \end{array}\right.
    \end{equation}
    is viewed as a system of equations for the complex vector $(s(z),q_1(z),q_2(z))$, then the Stieltjes transform of $F$, denoted by $s_F(z)$, together with the two functions denoted by $g_1(z)$ and $g_2(z)$, both of which are analytic on $\mathbb{C}^+$, will satisfy that $(s_F(z),g_1(z),g_2(z))$ is the unique solution to (\ref{eq Mn1: LSD of general}) in the set
    \begin{equation}\label{eq Mn1: set of general}
        U=\left\{(s(z),q_1(z),q_2(z)):\Im(s(z))>0,\Im(q_1(z))>0,\Im(zq_2(z))>0\right\}.
    \end{equation}
\end{lemma}
Since $m(z)=\overline{m(\bar{z})}$, $z\in\mathbb{C}^+$, the domains of $m(z)$, $g_1(z)$ and $g_2(z)$ in this theorem can be extended to $\mathbb{C}\backslash\mathbb{R}$ by letting $m(z)=\overline{m(\bar{z})}$, $g_1(z)=\overline{g_1(\bar{z})}$, and $g_2(z)=\overline{g_2(\bar{z})}$.

\subsection{Main Theorem}

Define
\begin{align*}
    G_n(x)\triangleq p\left(F^{\mathbf{S}_n}(x)-F^{c_n,H_{1n},H_{2n}}(x)\right),
\end{align*}
where $F^{c_n,H_{1n},H_{2n}}(x)$ is the distribution function defined by the Stieltjes transform $m_{F^{c_n,H_{1n},H_{2n}}}(z)$, which is the solution of $s(z)$ in \eqref{eq Mn1: LSD of general} with $c,H_1,H_2$ replaced by $c_n,H_{1n},H_{2n}$. The CLT for LSS of $\mathbf{S}_n$ is stated as follows.
\begin{theorem}\label{thm main: CLT for B_n}
    Under Assumption \ref{assumption main: CLT}, let $f_1,\dots,f_K$ be real functions on $\mathbb{R}$ that are analytic on an open interval containing
    {\small
    \begin{align}\label{interval main: CLT}
        &\left[\liminf_n\lambda_{\min}{(\mathbf{T}_{2n})}\left(\lambda_{\min}{(\mathbf{T}_{1n}^*\mathbf{T}_{1n})}I_{(0,1)}(c)\left(1-\sqrt{c}\right)^2I_{\left(\lambda_{\min}{(\mathbf{T}_{2n})}>0\right)}+\lambda_{\max}{(\mathbf{T}_{1n}^*\mathbf{T}_{1n})}\left(1+\sqrt{c}\right)^2I_{\left(\lambda_{\min}{(\mathbf{T}_{2n})}\leq0\right)}\right)\right.,\nonumber\\
        &\ \left.\limsup_n\lambda_{\max}{(\mathbf{T}_{2n})}\lambda_{\max}{(\mathbf{T}_{1n}^*\mathbf{T}_{1n})}(1+\sqrt{c})^2\right].
    \end{align}}
    Then the following statements hold.
    \begin{itemize}
        \item[(a)] The random vector
        \begin{align}\label{eq main: int f(x) dG_n(x)}
            \left(\int_{\mathbb{R}}f_1(x)\mathrm{d}G_n(x),\dots,\int_{\mathbb{R}}f_K(x)\mathrm{d}G_n(x)\right)
        \end{align}
        forms a tight sequence in $n$.
        \item[(b)] Denote $\theta_x\triangleq\mathbb{E}(x_{jk}^2)$, $\kappa_x\triangleq\mathbb{E}|x_{jk}|^4-\left|\mathbb{E}(x_{jk}^2)\right|^2-2\left(\mathbb{E}|x_{jk}|^2\right)^2=\mathbb{E}|x_{jk}|^4-\left|\mathbb{E}(x_{jk}^2)\right|^2-2$, $j=1,\dots,p$, $k=1,\dots,n$, then the random vector \eqref{eq main: int f(x) dG_n(x)} converges weakly to a Gaussian vector $\left(X_{f_1},\dots,X_{f_K}\right)$ with mean
        \begin{align}\label{eq main: E of CLT}
            \mathbb{E}(X_f)=-\frac{1}{2\pi i}\oint_{\mathcal{C}}f(z)\frac{\partial}{\partial_z}h_e(z)\mathrm{d}z
        \end{align}
        and covariance function
        \begin{align}\label{eq main: Cov of CLT}
            \mathrm{Cov}(X_f,X_g)=-\frac{1}{4\pi^2}\oint_{\mathcal{C}_1}\oint_{\mathcal{C}_2}f(z_1)g(z_2)\frac{\partial^2}{\partial z_1\partial z_2}h_{cov}(z_1,z_2)\mathrm{d}z_1\mathrm{d}z_2.
        \end{align}
        Here $h_e(z)$ and $h_{cov}(z_1,z_2)$ are the limits  of two functions $h_{e,n}(z)$ and $h_{cov,n}(z_1,z_2)$, whose definition are given as follows:
        \begin{align}\label{def main: h_[e,n], h_[cov,n]}
            h_{e,n}(z)&\triangleq-\frac{1}{2}\log\left[1-\frac{|\theta_x|^2}{z^2n^2}\mathrm{tr}\left(\mathbf{\Upsilon}_{1n}(z)\mathbf{\Upsilon}_{1n}'(z)\right)\mathrm{tr}\left(\mathbf{\Upsilon}_{2n}(z)\mathbf{\Upsilon}_{2n}'(z)\right)\right]\\
            &\quad+\frac{1}{2}\frac{\kappa_x}{z^2n^2}\sum_{l=1}^p\left(\mathbf{e}_l^*\mathbf{\Upsilon}_{1n}(z)\mathbf{e}_l\right)^2\sum_{k=1}^n\left(\mathbf{e}_k^*\mathbf{\Upsilon}_{2n}(z)\mathbf{e}_k\right)^2\nonumber\\
            &\xrightarrow{n\to+\infty}h_e(z),\ z\in\mathcal{C},\nonumber\\
            h_{cov,n}(z_1,z_2)&\triangleq-\log\left[1-\frac{1}{z_1z_2}\frac{z_1g_{1}(z_1)-z_2g_{1}(z_2)}{g_{2}(z_1)-g_{2}(z_2)}\frac{z_1g_2(z_1)-z_2g_2(z_2)}{g_1(z_1)-g_1(z_2)}\right]\nonumber\\
            &\quad-\log\left[1-\frac{|\theta_x|^2}{z_1z_2n^2}\mathrm{tr}\left(\mathbf{\Upsilon}_{1n}(z_1)\mathbf{\Upsilon}_{1n}'(z_2)\right)\mathrm{tr}\left(\mathbf{\Upsilon}_{2n}(z_1)\mathbf{\Upsilon}_{2n}'(z_2)\right)\right]\nonumber\\
            &\quad+\frac{\kappa_x}{z_1z_2}\left(\frac{1}{n}\sum_{l=1}^p\mathbf{e}_l^*\mathbf{\Upsilon}_{1n}(z_1)\mathbf{e}_l\mathbf{e}_l^*\mathbf{\Upsilon}_{1n}(z_2)\mathbf{e}_l\right)\left(\frac{1}{n}\sum_{k=1}^n\mathbf{e}_k^*\mathbf{\Upsilon}_{2n}(z_1)\mathbf{e}_k\mathbf{e}_k^*\mathbf{\Upsilon}_{2n}(z_2)\mathbf{e}_k\right)\nonumber\\
            &\xrightarrow{n\to\infty}h_{cov}(z_1,z_2),\ z_1\in\mathcal{C}_1,z_2\in\mathcal{C}_2,\nonumber
        \end{align}
        where $\mathbf{\Upsilon}_{1n}(z)\triangleq(\mathbf{I}_p+g_2(z)\mathbf{T}_{1n}^*\mathbf{T}_{1n})^{-1}\mathbf{T}_{1n}^*\mathbf{T}_{1n}$, $\mathbf{\Upsilon}_{2n}(z)\triangleq(\mathbf{I}_n+g_1(z)\mathbf{T}_{2n})^{-1}\mathbf{T}_{2n}$, and $g_1(z)$, $g_2(z)$ are defined in \eqref{eq Mn1: LSD of general}. The contours  are taken in the positive direction  enclosing the interval \eqref{interval main: CLT} with $0\notin\mathcal{C}\cup\mathcal{C}_1\cup\mathcal{C}_2$. Moreover, we may assume that the two contours in \eqref{eq main: Cov of CLT} are non-overlapping.
    \end{itemize}
\end{theorem}

\begin{remark}
   The functions $h_{e,n}(z)$ and $h_{cov,n}(z_1,z_2)$ are well defined on  contours in the theorem.  We summarize the relevant analytic properties as follows.
    \begin{itemize}

    \item[(1)] For $z\in\mathbb C^+$, the functions $g_1(z)$ and $g_2(z)$ are determined by the unique solution of \eqref{eq Mn1: LSD of general} belonging to the set in \eqref{eq Mn1: set of general}. Their values in $\mathbb C^-$ are defined by conjugate symmetry, while their values at real points of the contours are implied by (A.45) and (A.48) in the supplementary material.

        \item[(2)] The existence of the inverses of matrices $\mathbf{I}_p+g_2(z)\mathbf{T}_{1n}^*\mathbf{T}_{1n}$ and $\mathbf{I}_n+g_1(z)\mathbf{T}_{2n}$, can be guaranteed by Lemma A.28.
        \item[(3)] It follows from equations (114) and (292) in the supplementary material that quotients  $\frac{z_1g_{1}(z_1)-z_2g_{1}(z_2)}{g_{2}(z_1)-g_{2}(z_2)}$ and $\frac{z_1g_2(z_1)-z_2g_2(z_2)}{g_1(z_1)-g_1(z_2)}$ are well defined for any $z_1\in\mathcal{C}_1,z_2\in\mathcal{C}_2$.  Both quotients are understood in the usual sense when their denominators are nonzero; otherwise, they are defined by their unique analytic continuations $c\int\frac{x^2}{(1+g_2(z_1)x)(1+g_2(z_2)x)}\mathrm{d}H_1(x)$ and $\int\frac{y^2}{(1+g_1(z_1)y)(1+g_1(z_2)y)}\mathrm{d}H_2(y)$, respectively.
        \item[(4)] All logarithms in the expressions for $h_{e,n}(z)$ and $h_{cov,n}(z_1,z_2)$ are taken on the branch defined by $\log(1-z)=-\sum_{k=1}^{+\infty}\frac{z^k}{k}$, $|z|<1$. Equations (111), (235) and (D.143) in supplementary material ensure that for $n$ large enough, there is a constant $0<c_0\leq1$ such that
        \begin{align*}
            \sup_{z_1\in\mathcal{C}_1,z_2\in\mathcal{C}_2}\left|\frac{1}{z_1z_2}\frac{z_1g_{1}(z_1)-z_2g_{1}(z_2)}{g_{2}(z_1)-g_{2}(z_2)}\frac{z_1g_2(z_1)-z_2g_2(z_2)}{g_1(z_1)-g_1(z_2)}\right|\leq&1-\frac{c_0}{2},\\
            \sup_{z_1\in\mathcal{C}_1,z_2\in\mathcal{C}_2}\left|\frac{|\theta_x|^2}{z_1z_2n^2}\mathrm{tr}\left(\mathbf{\Upsilon}_{1n}(z_1)\mathbf{\Upsilon}_{1n}'(z_2)\right)\mathrm{tr}\left(\mathbf{\Upsilon}_{2n}(z_1)\mathbf{\Upsilon}_{2n}'(z_2)\right)\right|\leq&1-\frac{c_0}{2},\\
            \sup_{z\in\mathcal{C}}\left|\frac{|\theta_x|^2}{z^2n^2}\mathrm{tr}\left(\mathbf{\Upsilon}_{1n}(z)\mathbf{\Upsilon}_{1n}'(z)\right)\mathrm{tr}\left(\mathbf{\Upsilon}_{2n}(z)\mathbf{\Upsilon}_{2n}'(z)\right)\right|\leq&1-\frac{c_0}{2}.
        \end{align*}
        Thus, these logarithms are single-valued and analytic in open neighborhoods of $\mathcal{C}$, or $\mathcal{C}_1$ and $\mathcal{C}_2$.
    \end{itemize}
\end{remark}

\begin{remark}
Under the conditions in \citet{bai2019central} and \citet{li2021central}, the two quantities $h_{e,n}(z)$ and $h_{cov,n}(z_1,z_2)$ simplify to expressions involving only $\theta_x$, $\kappa_x$, $g_1(z)$, $g_2(z)$, $H_{1n}$, and $H_{2n}$. The existence of their limits is then guaranteed by Assumption \ref{assumption main: CLT}(3). The resulting expressions for the limiting mean and covariance coincide with those in \citet{bai2019central} and \citet{li2021central}.
\end{remark}

\subsection{The Proof of Theorem \ref{thm main: CLT for B_n}}
We prove Theorem \ref{thm main: CLT for B_n} by establishing a CLT for the Stieltjes transform of the ESD of $\mathbf S_n$. The key observation is that the LSS can be expressed as contour integrals of the Stieltjes transform.

Let $m_n(z)\triangleq m_{F^{\mathbf{S}_n}}(z)$ denote the Stieltjes transform of $F^{\mathbf{S}_n}$ and $m_n^0(z)\triangleq m_{F^{c_n,H_{1n},H_{2n}}}(z)$ denote the Stieltjes transform of $F^{c_n,H_{1n},H_{2n}}$. It follows from Cauchy's  integral formula and  (18) that
\begin{align}\label{eq main: Cauchy formula}
    \int_{\mathbb{R}}f(x)\mathrm{d}G_n(x)=-\frac{1}{2\pi i}\oint_{\mathcal{C}}f(z)m_{G_n}(z)\mathrm{d}z=-\frac{1}{2\pi i}\oint_{\mathcal{C}}f(z)M_n(z)\mathrm{d}z,
\end{align}
where $f\in\{f_1,\dots,f_K\}$, $M_n(z)\triangleq m_{G_n}(z)=p\left(m_n(z)-m_n^0(z)\right)$ and the contour $\mathcal{C}$ is defined as follows. Let $v_0$ be any sufficiently small positive number and choose
{\footnotesize
\begin{align*}
    &x_r\in\left(\limsup_n\lambda_{\max}{(\mathbf{T}_{2n})}\lambda_{\max}{(\mathbf{T}_{1n}^*\mathbf{T}_{1n})}\left(1+\sqrt{c}\right)^2,+\infty\right),\\
    &x_l\in\left\{\begin{array}{ll}
       \Big(-\infty,0\Big), & \text{if} \ \liminf_n\lambda_{\min}{(\mathbf{T}_{2n})}>0\\
        &\quad\ \text{and}\ \liminf_n\lambda_{\min}{(\mathbf{T}_{1n}^*\mathbf{T}_{1n})} I_{(0,1)}(c)=0,\\
       \left(0,\liminf_n\lambda_{\min}{(\mathbf{T}_{2n})}\lambda_{\min}{(\mathbf{T}_{1n}^*\mathbf{T}_{1n})}\left(1-\sqrt{c}\right)^2I_{(0,1)}(c)\right),  & \text{if}\ \liminf_n\lambda_{\min}{(\mathbf{T}_{2n})}\lambda_{\min}{(\mathbf{T}_{1n}^*\mathbf{T}_{1n})}I_{(0,1)}(c)>0, \\
       \left(-\infty,\liminf_n\lambda_{\min}{(\mathbf{T}_{2n})}\lambda_{\max}{(\mathbf{T}_{1n}^*\mathbf{T}_{1n})}\left(1+\sqrt{c}\right)^2\right),  & \text{if}\ \liminf_n\lambda_{\min}{(\mathbf{T}_{2n})}\leq0,
    \end{array}\right.
\end{align*}}
such that $g_2(x_l)g_2(x_r)\neq0$.
Then we define the segment
\begin{align*}
    \mathcal{C}_u\triangleq\{x+iv_0:x\in[x_l,x_r]\},
\end{align*}
and contours
\begin{align*}
    \mathcal{C}^+\triangleq\{x_l+iv:v\in[0,v_0]\}\cup\mathcal{C}_u\cup\{x_r+iv:v\in[0,v_0]\}\quad\text{and}\quad\mathcal{C}\triangleq\mathcal{C}^+\cup\overline{\mathcal{C}^+}.
\end{align*}
By construction, $x_l,x_r\neq 0$, and  $$0<\min\{|x_l|,x_r,v_0\}\leq|z|\leq\max\left\{\left(x_l^2+v_0^2\right)^{\frac{1}{2}},\left(x_r^2+v_0^2\right)^{\frac{1}{2}}\right\}<+\infty.$$
Following \citet{bai2004CLT}, we construct a truncated process $\widehat{M}_n(z)$, $n\in\mathbb{N}^*$, which is sufficiently close to $M_n(z)$. We choose $\epsilon_n\geq n^{-\alpha}$ for some $\alpha\in(0,1)$. Let
\begin{align*}
    \mathcal{C}_l\triangleq\left\{x_l+iv:v\in\left[n^{-1}\epsilon_n,v_0\right]\right\}\quad\text{and}\quad\mathcal{C}_r\triangleq\left\{x_r+iv:v\in\left[n^{-1}\epsilon_n,v_0\right]\right\}.
\end{align*}
Then $\mathcal{C}_n=\mathcal{C}_l\cup\mathcal{C}_u\cup\mathcal{C}_r$. For $z=x+iv$, the process $\widehat{M}_n(\cdot)$ can now be defined as
\begin{equation}\label{def main: ^M_n(z)}
    \begin{aligned}
        \widehat{M}_n(z)\triangleq\left\{\begin{array}{ll}
            M_n\left(z\right), & \text{for}\ z\in\mathcal{C}_n, \\
            M_n\left(x_l+in^{-1}\epsilon_n\right), & \text{for}\ x=x_l,v\in\left[0,n^{-1}\epsilon_n\right],\\
            M_n\left(x_r+in^{-1}\epsilon_n\right), & \text{for}\ x=x_r,v\in\left[0,n^{-1}\epsilon_n\right].
        \end{array}\right.
    \end{aligned}
\end{equation}
We view $\widehat{M}_n(z)$, $z\in\mathcal{C}^+$  as a random element of the metric space $C(\mathcal{C}^+,\mathbb{R}^2)$ of continuous functions from $\mathcal{C}^+$ to $\mathbb{R}^2$.  We also extend its domain  from $\mathcal{C}^+$ to $\mathcal{C}^+\cup\overline{\mathcal{C}^+}$ by letting $\widehat{M}_n(z)=\overline{\widehat{M}_n(\bar{z})}$ for $z\in\overline{\mathcal{C}^+}\backslash\mathbb{R}$.

We next show that replacing $M_n(z)$ by $\widehat M_n(z)$ does not affect the limiting behavior of the contour integrals.
By \citet{bai2004CLT} and \citet{bai1993limit},
\begin{align*}
    \lambda_{\max}\left(\frac{1}{n}\mathbf{X}_n\mathbf{X}_n^*\right)\xrightarrow[n\to+\infty]{a.s.}\left(1+\sqrt{c}\right)^2\quad\text{and}\quad\lambda_{\min}\left(\frac{1}{n}\mathbf{X}_n\mathbf{X}_n^*\right)\xrightarrow[n\to+\infty]{a.s.}\left(1-\sqrt{c}\right)^2I_{(0,1)}(c).
\end{align*}
The upper and lower bounds for the extreme eigenvalues of $\mathbf{S}_n$ depend largely on the signs of $\lambda_{\max}(\mathbf{T}_{2n})$ and $\lambda_{\min}(\mathbf{T}_{2n})$. Since we have assumed $\lambda_{\max}(\mathbf{T}_{2n})>0$ for  all sufficiently large $n$, we have
\begin{align*}
    \lambda_{\max}(\mathbf{S}_n)\leq\lambda_{\max}{(\mathbf{T}_{2n})}\lambda_{\max}{(\mathbf{T}_{1n}^*\mathbf{T}_{1n})}\lambda_{\max}{\left(\frac{1}{n}\mathbf{X}_n\mathbf{X}_n^*\right)}
    <x_r\quad \text{a.s.,}
\end{align*}
and
\begin{align*}
    \lambda_{\min}(\mathbf{S}_n)\geq\left\{\begin{array}{ll}
        \lambda_{\min}{(\mathbf{T}_{2n})}\lambda_{\min}{(\mathbf{T}_{1n}^*\mathbf{T}_{1n})}\lambda_{\min}{\left(\frac{1}{n}\mathbf{X}_n\mathbf{X}_n^*\right)}
        >x_l, & \lambda_{\min}{(\mathbf{T}_{2n})}>0 \\
        \lambda_{\min}{(\mathbf{T}_{2n})}\lambda_{\max}{(\mathbf{T}_{1n}^*\mathbf{T}_{1n})}\lambda_{\max}{\left(\frac{1}{n}\mathbf{X}_n\mathbf{X}_n^*\right)}
        >x_l, & \lambda_{\min}{(\mathbf{T}_{2n})}\leq0
    \end{array}\right.\ \text{a.s.}
\end{align*}
for  all sufficiently large $n$. Consequently, with probability 1,
\begin{align*}
    \liminf_{n\to+\infty}\min\left(x_r-\lambda_{\max}(\mathbf{S}_n),\lambda_{\min}(\mathbf{S}_n)-x_l\right)>0.
\end{align*}
By an argument analogous to the proof of Theorem 2.1 on pages 1847-1848 of \citet{bai2019central}, we obtain that for each $f\in\{f_1,\dots,f_K\}$,
\begin{align*}
    \left|\oint_\mathcal{C}f(z)\left(M_n(z)-\widehat{M}_n(z)\right)\mathrm{d}z\right|\xrightarrow{n\to+\infty}0
\end{align*}
with probability 1. Since the mapping
\begin{align*}
    \widehat{M}_n(\cdot)\to\left(-\frac{1}{2\pi i}\oint f_1(z)\widehat{M}_n(z)\mathrm{d}z,\dots,-\frac{1}{2\pi i}\oint f_K(z)\widehat{M}_n(z)\mathrm{d}z\right)
\end{align*}
is continuous, Theorem \ref{thm main: CLT for B_n} follows from the continuous mapping theorem and the following  Lemma \ref{lemma main: CLT for M_n(z)}.
The proof of the lemma is given in the supplementary material .

\begin{lemma}\label{lemma main: CLT for M_n(z)}
    Under Assumption \ref{assumption main: CLT}, $\widehat{M}_n(z)$ forms a tight sequence in $C(\mathcal{C}^+,\mathbb{R}^2)$. Moreover, if the convergence conditions in \eqref{def main: h_[e,n], h_[cov,n]} also hold,
    $\widehat{M}_n(z)$ converges weakly to a two-dimensional Gaussian process $M(\cdot)$ satisfying for $z\in\mathcal{C}^+$,
    \begin{align}\label{eq main: E of Lemma}
        \mathbb{E}M(z)=\frac{\partial}{\partial z}h_e(z),
    \end{align}
    and for $z_1,z_2\in\mathcal{C}^+\cup\overline{\mathcal{C}^+}$ with $\overline{\mathcal{C}^+}=\{\bar{z}:z\in\mathcal{C}^+\}$,
    \begin{align}\label{eq main: Cov of Lemma}
        \mathrm{Cov}(M(z_1),M(z_2))=\mathbb{E}[(M(z_1)-\mathbb{E}M(z_1))(M(z_2)-\mathbb{E}M(z_2))]=\frac{\partial^2}{\partial z_1\partial z_2}h_{cov}(z_1,z_2).
    \end{align}
\end{lemma}

\section{Simulation}\label{sec simulation}
We conduct two Monte Carlo experiments to assess the accuracy of the Gaussian approximation in Theorem \ref{thm main: CLT for B_n}. Both experiments involve non-diagonal population matrices.
The first experiment considers an indefinite $\mathbf T_{2n}$, whereas the second uses a positive semidefinite $\mathbf T_{2n}$ constructed from a sample covariance matrix. In both experiments, the matrices $\mathbf{T}_{1n}$ and $\mathbf{T}_{2n}$ are fixed across Monte Carlo replications.

For a real number $r$ outside the interval in \eqref{interval main: CLT}, take $f_r(x)=(x-r)^{-1}$. The corresponding linear spectral statistic is
\begin{align*}
    M_n(r)=\int_{\mathbb R}f_r(x)\,\mathrm dG_n(x)=\operatorname{tr}\left[(\mathbf S_n-r\mathbf I_p)^{-1}\right]-p\,m_n^0(r),\nonumber
\end{align*}
where $m_n^0(r)$ is the Stieltjes transform of $F^{c_n,H_{1n},H_{2n}}$. According to Theorem \ref{thm main: CLT for B_n},
$$
M_n(r)\xrightarrow{w}\mathcal N\bigl(\mu(r),\sigma^2(r)\bigr),
$$
with $\mu(r)=\left.\frac{\partial h_e(z)}{\partial z}\right|_{z=r}$ and $\sigma^2(r)=\left.\frac{\partial^2h_{cov}(z_1,z_2)}{\partial z_1\partial z_2}\right|_{z_1=z_2=r}$. For each configuration, we solve \eqref{eq Mn1: LSD of general} with $(c,H_1,H_2)$ replaced by $(c_n,H_{1n},H_{2n})$ to obtain $m_n^0$ and the finite-dimensional functions $g_{1n}^0$ and $g_{2n}^0$. Replacing $g_1$ and $g_2$ in \eqref{def main: h_[e,n], h_[cov,n]} by $g_{1n}^0$ and $g_{2n}^0$, respectively, we have two estimators $\widehat h_{e,n}$ and $\widehat h_{cov,n}$. We use
\begin{align*}
    \widehat\mu(r_0)&=\left.\frac{\partial\widehat h_{e,n}(z)}{\partial z}\right|_{z=r_0},
    &\widehat\sigma^2(r_0)&=\left.\frac{\partial^2\widehat h_{cov,n}(z_1,z_2)}{\partial z_1\partial z_2}\right|_{z_1=z_2=r_0}
\end{align*}
as   finite-sample approximations to the limiting mean and variance.

For $N$ independent replications, we generate $\mathbf X_n^{(1)},\ldots,\mathbf X_n^{(N)}$ and compute
$$
M_n^{(l)}(r_0)
=\operatorname{tr}\left[(\mathbf S_n^{(l)}-r_0\mathbf I_p)^{-1}\right]-p\,m_n^0(r_0),
\qquad l=1,\ldots,N.
$$
We compare  the empirical distribution of the standardized statistics
$$
Z_n^{(l)}
=\frac{M_n^{(l)}(r_0)-\widehat\mu(r_0)}{\sqrt{\widehat\sigma^2(r_0)}},
\qquad l=1,\ldots,N,
$$
with the standard normal distribution using normal Q--Q plots and histogram.

\subsection{Experiment 1}

\begin{figure}[htbp]
    \centering
    \includegraphics[width=1\textwidth]{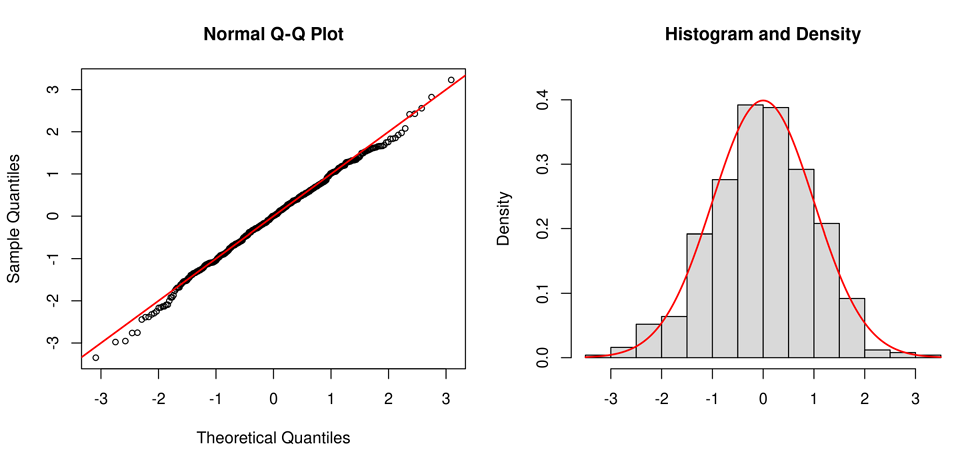}
    \caption{Normal Q--Q plot (left) and histogram (right) of the standardized statistics in Experiment 1, based on $N=800$ replications. The red line in the Q--Q plot is $y=x$; the  red curves in the right panel is standard normal density.}
    \label{fig: example 1}
\end{figure}

We define the following matrices:
\begin{align*}
    \mathbf T_{1n}&=\mathbf I_p+\begin{pmatrix}
        \mathbf{0}_{p-1}&\mathbf{I}_{p-1}\\
        0&\mathbf{0}'_{p-1}
    \end{pmatrix},&\mathbf T_{2n}&=\mathbf T_{3n}\mathbf J_n\mathbf T_{3n}',\\
    \mathbf T_{3n}&=\mathbf I_{\frac{n}{2}}\otimes\begin{pmatrix}
        \frac12&\frac{\sqrt3}{2}\\
        -\frac{\sqrt3}{2}&\frac12
    \end{pmatrix},&\mathbf J_n&=\mathbf I_{\frac{n}{2}}\otimes\begin{pmatrix}
        1&0\\0&-1
    \end{pmatrix}.
\end{align*}
Here $\mathbf T_{1n}'\mathbf T_{1n}$ is non-diagonal, and $\mathbf T_{2n}$ is non-diagonal and indefinite, with eigenvalues $1$ and $-1$ of equal multiplicity. We set $(p,n)=(200,100)$ and $r_0=30$, and generate $N=800$ independent matrices $\mathbf X_n^{(l)}$ with i.i.d. Rademacher entries satisfying
$$
\mathrm{P}\left(x_{jk}^{(l)}=1\right)=\mathrm{P}\left(x_{jk}^{(l)}=-1\right)=\frac12.
$$
Since $\|\mathbf T_{1n}\|\le2$ and $\|\mathbf T_{2n}\|=1$, the choice $r_0=30>4\left(1+\sqrt2\right)^2$ places $r_0$ to the right of the interval in \eqref{interval main: CLT} almost surely. For each replication, we form
$$
\mathbf S_n^{(l)}
=\frac1n\mathbf T_{1n}\mathbf X_n^{(l)}\mathbf T_{2n}\left(\mathbf X_n^{(l)}\right)'\mathbf T_{1n}',
\qquad l=1,\ldots,N.
$$
Figure \ref{fig: example 1} compares the empirical quantiles and histogram of the standardized statistics with their standard normal counterparts and shows that the standardized statistic  is close to the standard normal distribution.

\subsection{Experiment 2}

We next use the same construction of $\mathbf T_{1n}$  as in Experiment 1 and set
$
\mathbf T_{2n}=\frac1n\mathbf Y_n\mathbf Y_n',
$
where $\mathbf Y_n$ is an $n\times q$ matrix with i.i.d. Rademacher entries, independent of $\mathbf X_n$. We generate $\mathbf Y_n$ once and fix the resulting $\mathbf T_{2n}$ throughout the experiment. Thus, both population matrices are fixed, with $\mathbf T_{2n}$ positive semidefinite and non-diagonal.

\begin{figure}[htbp]
    \centering
    \includegraphics[width=1\textwidth]{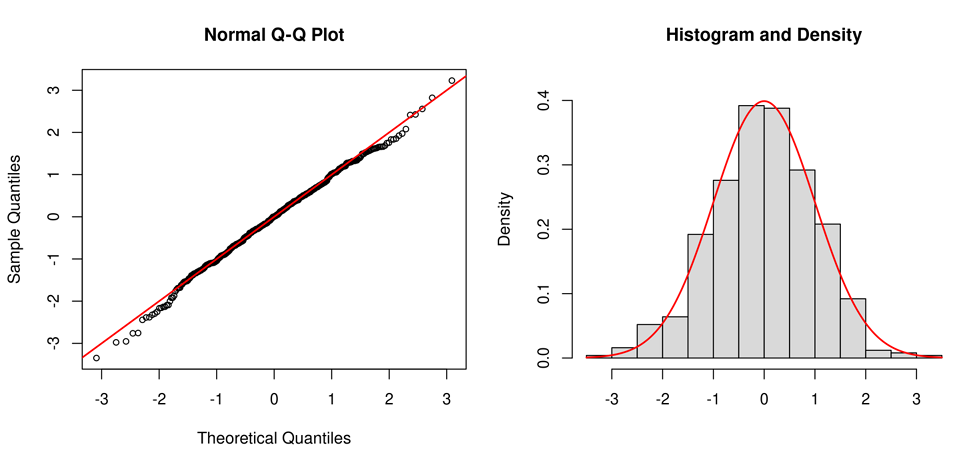}
    \caption{Normal Q--Q plot (left) and histogram (right) of the standardized statistics in experiment 2, based on $N=500$ replications. The red line in the Q--Q plot is $y=x$; the  red curves in the right panel is standard normal density.}
    \label{fig: example 2}
\end{figure}

We set $(p,n,q)=(160,240,320)$, $r_0=80$, and $N=500$. With $p/n=2/3$ and $q/n=4/3$, the asymptotic upper bound for the interval in \eqref{interval main: CLT} is
$$
4\left(1+\sqrt{2/3}\right)^2\left(1+\sqrt{4/3}\right)^2\approx61.28<80.
$$
Keeping $\mathbf Y_n$ fixed, we generate $N$ independent matrices $\mathbf X_n^{(l)}$ with i.i.d. Rademacher entries and compute
$$
\mathbf S_n^{(l)}
=\frac{1}{n^2}\mathbf T_{1n}\mathbf X_n^{(l)}\mathbf Y_n\mathbf Y_n'\left(\mathbf X_n^{(l)}\right)'\mathbf T_{1n}',
\qquad l=1,\ldots,N.
$$
Figure \ref{fig: example 2} presents the normal Q--Q plot and histogram of the standardized statistics.  Both plots demonstrate close agreement between the empirical distribution and the standard normal distribution.

\bibliographystyle{chicago}
\bibliography{references}

\end{document}